\documentclass[11pt]{article}
\usepackage[a4paper,margin=1in]{geometry}
\usepackage[T1]{fontenc}
\usepackage{lmodern}
\usepackage{amsmath,amssymb,amsthm}
\usepackage{hyperref}
\newtheorem{theorem}{Theorem}[section]
\newtheorem{lemma}[theorem]{Lemma}
\newtheorem{corollary}[theorem]{Corollary}
\theoremstyle{definition}
\newtheorem{definition}[theorem]{Definition}
\theoremstyle{remark}

\numberwithin{equation}{section}
\newcommand{\qp}[2]{(#1;q)_{#2}}
\newcommand{\cq}{c_q}
\title{\textbf{A symmetric $q$-extended beta function and its gamma companion}}
\author{\textbf {S. Ahmad Ali}\\[3pt]
{\normalsize Department of Mathematics \& Computer Science,}\\
{\normalsize Babu Banarasi Das University,}\\
{\normalsize Lucknow 226\,028, Uttar Pradesh, India}\\
{\normalsize Email: \texttt{ali.bbdu@gmail.com}}}
\date{}

\begin{document}
\maketitle

\begin{abstract}
We introduce a symmetric $q$-exponential deformation of a continuous beta integral of 
Ramanujan--Askey--Roy type. The resulting function reduces at zero extension parameter to a 
quotient of $q$-gamma functions, is completely monotone in the extension parameter, and has an expansion 
in powers of $q^x$ with positive coefficients for real remaining parameters. 
We establish contiguous and $q$-difference relations and give an explicit three-dimensional moment system, and prove that the function satisfies scalar
$q$-difference equations of order at most three. 
A gamma companion is also
introduced; it tends to a Macdonald function as $q\to1$, satisfies a
recurrence and an explicit second-order $q$-difference equation, and the
latter has a formal power-series solution involving the series factor of
Jackson's first $q$-Bessel function.
\end{abstract}



%.........................................................................................Section 1

\section{Introduction}
The beta and gamma functions are basic tools in special functions and probability; for historical background on the gamma function, see Davis \cite{Davis}. In Legendre's notation,
\begin{equation}\label{eq:gamma}
\Gamma(x)=\int_0^\infty t^{x-1}e^{-t}\,dt,\qquad x>0 ,
\end{equation}
and it is characterised among positive functions by $f(1)=1$, the recurrence $f(x+1)=xf(x)$, and logarithmic convexity (the Bohr--Mollerup theorem) \cite{Davis}. Euler's first integral, the beta function, is connected with it by
\begin{equation}\label{eq:beta}
B(x,y)=\int_0^1t^{x-1}(1-t)^{y-1}\,dt=\frac{\Gamma(x)\Gamma(y)}{\Gamma(x+y)} .
\end{equation}

The $q$-gamma and $q$-beta functions have product and Jackson-integral representations; see \cite{Askey1978,GR}. Ordinary-integral representations on the positive half-line form a related but distinct approach. Ramanujan stated such an integral in 1915, and Hardy supplied a proof \cite{Ramanujan,Hardy1915}. In the notation used below, with the $q$-gamma function of Section~2, it reads
\begin{equation}\label{eq:ramint}
\int_0^\infty t^{x-1}\,\frac{(-q^{x+y}t;q)_\infty}{(-t;q)_\infty}\,dt
=\Gamma(x)\,\Gamma(1-x)\,\frac{\Gamma_q(y)}{\Gamma_q(1-x)\,\Gamma_q(x+y)},
\end{equation}
for $x>0$ and $y>0$. At positive integer $x$, the right-hand side is interpreted by a limit.
Askey and Roy \cite{AskeyRoy} extended \eqref{eq:ramint} by replacing the one-sided weight with a weight built from two theta-type products: for positive $a$ and $b$ and a limit at integer $c$,
\begin{equation}\label{eq:askeyroy}
\int_0^\infty t^{c-1}\,\frac{(-q^{a+c}t,\,-q^{b+1-c}/t;q)_\infty}{(-t,\,-q/t;q)_\infty}\,dt
= \frac{\Gamma(c)\,\Gamma(1-c) \Gamma_q(a)\,\Gamma_q(b)}{\Gamma_q(c)\,\Gamma_q(1-c)\,\Gamma_q(a+b)} .
\end{equation}
This integral has been studied and extended by many authors; see Askey and others \cite{Askey1980,Askey1988,IsmailRahman,Vildanov}. The relation between the $q$-beta and $q$-gamma functions is expressed by the limit of the $q$-beta function as its second argument tends to infinity, which produces the $q$-gamma function after a rescaling by a power of $1-q$ \cite{GR}.

Chaudhry and Zubair introduced the generalised incomplete gamma functions, whose integrand contains the factor $\exp(-t-b/t)$ and which are useful in heat conduction problems \cite{CZ1994}; in their complete form, with lower limit zero, one obtains
\begin{equation}\label{eq:extgamma}
\begin{split}
\Gamma(x;p)&=\int_0^\infty s^{x-1}e^{-s-p/s}\,ds\\
&=2p^{x/2}K_x\bigl(2\sqrt p\bigr),
\end{split}
\end{equation}
where $K_x$ is the Macdonald function; here $p>0$, with the value at $p=0$ interpreted as $\Gamma(x)$ for $x>0$ \cite{CZ2002}. For further properties and applications, see \cite{CZ2002,CZbook}. In 1997 Chaudhry, Qadir, Rafique and Zubair extended Euler's beta function by
\begin{equation}\label{eq:extbeta}
  B(x,y;p) = \int_0^1 t^{x-1}(1-t)^{y-1} \exp\Bigl(-\frac{p}{t(1-t)}\Bigr)\,dt, \quad p \ge 0,
\end{equation}
which reduces to \eqref{eq:beta} when $p$ vanishes and has connections with the Macdonald, error and Whittaker functions \cite{CQRZ}. The choice $t=u/(1+u)$ in \eqref{eq:extbeta} gives the equivalent form
\begin{equation}\label{eq:extbetau}
B(x,y;p)=e^{-2p}\int_0^\infty\frac{u^{x-1}\,e^{-p(u+1/u)}}{(1+u)^{x+y}}\,du .
\end{equation}
Chaudhry, Qadir, Srivastava and Paris used the extended beta function to define extended Gauss and confluent hypergeometric functions \cite{CQSP}. Related families with confluent-hypergeometric kernels were studied by Luo, Milovanovi\'c and Agarwal \cite{LMA}.

In this paper we introduce a $q$-extended beta function in which the kernel is a $q$-exponential, together with a companion $q$-extended gamma function. Our purpose is a specific symmetric $q$-exponential deformation, rather than a unique or canonical $q$-analogue of \eqref{eq:extbeta}. General nonlinear changes of variable in ordinary integrals, such as the one leading to \eqref{eq:extbetau}, cannot be transferred directly to Jackson integrals over the unit interval. We therefore start from the integral \eqref{eq:askeyroy} over the half-line, whose weight is symmetric. The kernel is chosen to be invariant under $t\mapsto q/t$, the substitution that exchanges the two parameters of this weight; the $q$-exponential is used because it has the functional equation \eqref{eq:eshift}, which drives all the difference relations below. With the one-sided weight of \eqref{eq:ramint} the same symmetry argument does not apply, because the substitution $t\mapsto q/t$ does not carry the weight for $(x,y)$ into the one for $(y,x)$: $(-q/s;q)_{x+y}$ is not a monomial multiple of $(-s;q)_{x+y}$.

De Sole and Kac \cite{DeSoleKac} studied Jackson-integral representations of the $q$-gamma and $q$-beta functions and obtained a manifestly symmetric $q$-beta representation using a reciprocal substitution. Our construction instead deforms the ordinary integral \eqref{eq:rar} by a symmetric product of two $q$-exponentials. The deformation and the resulting parameter expansions and finite-dimensional difference systems are the focus here.

Our principal results are the expansion in powers of $q^x$ (Theorem~\ref{thm:expansion}), the explicit moment system (Theorem~\ref{thm:sys}), and the finite-order difference equations in the extension and argument parameters (Theorems~\ref{thm:qde} and \ref{thm:xrec}). The classical limit is $e^{2p}B(x,y;p)$; Corollary~\ref{cor:norm} removes this factor by a simple normalisation. The gamma companion satisfies an explicit second-order equation (Theorem~\ref{thm:gam}) with a formal power-series solution of $q$-Bessel type (see \eqref{eq:Gformal}); its relation to the beta integral requires a one-sided auxiliary kernel (Theorem~\ref{thm:rel}).

The paper is organised as follows. Section~2 fixes notation and collects known results, Section~3 studies the $q$-extended beta function, Section~4 the $q$-extended gamma function, and Section~5 contains the conclusions.

%.........................................................................................Section 2

\section{Preliminaries}
This section fixes notation and collects the results required in the subsequent sections. We first introduce the $q$-shifted factorial and the $q$-exponential, and then record the properties of the weight function and recall Ramanujan--Askey--Roy integral on which our definition of the $q$-extended beta function rests.

Let $0<q<1$. We set $L=\log\frac1q$ and $c_q=\frac{1-q}{L}$,
so that $\cq$ tends to one as $q$ tends to one. For real $s$, wherever the quotient is defined, the $q$-shifted factorial is

\begin{equation}\label{eq:qpoch}
\qp{a}{s}=\frac{\qp{a}{\infty}}{\qp{aq^s}{\infty}}.
\end{equation}
The $q$-number is $[s]_q=\frac{1-q^s}{1-q}$.
The $q$-gamma function is defined as
\begin{equation}\label{eq:qdefs}
\Gamma_q(x)=(1-q)^{1-x}\frac{\qp{q}{\infty}}{\qp{q^x}{\infty}} .
\end{equation}
The $q$-exponential, for $w\ge0$, is defined as
\begin{equation}\label{eq:eq}
\begin{split}
e_q(-w)&=\frac1{\qp{-(1-q)w}{\infty}}\\
&=\prod_{j=0}^\infty\frac1{1+(1-q)q^jw},
\end{split}
\end{equation}
which lies in the interval $(0,1]$ and tends to $e^{-w}$ as $q$ tends to one. Replacing $w$ by $qw$ in \eqref{eq:eq} removes the factor with $j=0$ and gives the functional equation
\begin{equation}\label{eq:eshift}
e_q(-qw)=\bigl(1+(1-q)w\bigr)\,e_q(-w).
\end{equation}

The weight with which the $q$-beta integral is built is, for real $x$ and $y$ and for $t>0$,
\begin{equation}\label{eq:weight}
\begin{split}
w_{x,y}(t)&=\frac{(-q^{y}t,\,-q^{x+1}/t;q)_\infty}{(-t,\,-q/t;q)_\infty}\\
&=\frac1{(-t;q)_y\,(-q/t;q)_x},
\end{split}
\end{equation}
where the second expression follows from \eqref{eq:qpoch}. Comparison with \eqref{eq:askeyroy} shows that $w_{x,y}(t)/t$ is the integrand of \eqref{eq:askeyroy} with $c=0$, $a=y$ and $b=x$. The identities obtained by shifting the parameters or the variable are collected in the next lemma and proved directly from the infinite-product form of \eqref{eq:weight}.

\begin{lemma}[Shift identities of the weight]\label{lem:wid}
For all $t>0$,
\begin{align}
w_{x,y}(q/t)&=w_{y,x}(t),\label{eq:wsym}\\
w_{x,y}(t)&=\Bigl(1+\frac{q^{x+1}}t\Bigr)w_{x+1,y}(t)\notag\\
&=(1+q^yt)\,w_{x,y+1}(t),\label{eq:wshift}\\
t\,w_{x,y}(t)&=q^{1-y}\bigl(w_{x,y-1}(t)-w_{x,y}(t)\bigr),\notag\\
\frac qt\,w_{x,y}(t)&=q^{1-x}\bigl(w_{x-1,y}(t)-w_{x,y}(t)\bigr),\label{eq:wmult}\\
w_{x,y}(qt)\,(1+q^yt)&=w_{x,y}(t)\,(t+q^x).\label{eq:wqshift}
\end{align}
\end{lemma}

\begin{proof}
By \eqref{eq:qpoch}, the first form of \eqref{eq:weight} is
\[
w_{x,y}(t)=\frac{(-q^{y}t,\,-q^{x+1}/t;q)_\infty}
{(-t,\,-q/t;q)_\infty}.
\]
Replacing $t$ by $q/t$ gives
\begin{align*}
w_{x,y}(q/t)&=\frac{(-q^{y+1}/t;q)_\infty\,(-q^{x}t;q)_\infty}
{(-q/t;q)_\infty\,(-t;q)_\infty}\\
&=w_{y,x}(t),
\end{align*}
which is \eqref{eq:wsym}.

For \eqref{eq:wshift}, $(-q^{x+1}/t;q)_\infty=(1+q^{x+1}/t)(-q^{x+2}/t;q)_\infty$,
so $w_{x,y}(t)=(1+q^{x+1}/t)\,w_{x+1,y}(t)$. Likewise
$(-q^{y}t;q)_\infty=(1+q^{y}t)(-q^{y+1}t;q)_\infty$ gives
$w_{x,y}(t)=(1+q^{y}t)\,w_{x,y+1}(t)$.

For \eqref{eq:wmult}, apply \eqref{eq:wshift} with $y$ replaced by $y-1$:
$w_{x,y-1}(t)=(1+q^{y-1}t)\,w_{x,y}(t)$. Hence
$w_{x,y-1}(t)-w_{x,y}(t)=q^{y-1}t\,w_{x,y}(t)$, which is the first relation.
Applying \eqref{eq:wshift} with $x$ replaced by $x-1$ gives
$w_{x-1,y}(t)=(1+q^{x}/t)\,w_{x,y}(t)$, so
$w_{x-1,y}(t)-w_{x,y}(t)=(q^{x}/t)\,w_{x,y}(t)$, which is the second relation.

Finally, for \eqref{eq:wqshift}, replace $t$ by $qt$ in the first form of $w_{x,y}$ and use
\begin{gather*}
(-q^{y+1}t;q)_\infty=\frac{(-q^{y}t;q)_\infty}{1+q^{y}t},\\
(-qt;q)_\infty=\frac{(-t;q)_\infty}{1+t},\\
(-q^{x}/t;q)_\infty=\Bigl(1+\frac{q^{x}}t\Bigr)(-q^{x+1}/t;q)_\infty,\\
(-1/t;q)_\infty=\Bigl(1+\frac1t\Bigr)(-q/t;q)_\infty .
\end{gather*}
This gives
\begin{align*}
w_{x,y}(qt)&=w_{x,y}(t)\,\frac{(1+q^{x}/t)(1+t)}{(1+q^{y}t)(1+1/t)}\\
&=w_{x,y}(t)\,\frac{t+q^{x}}{1+q^{y}t},
\end{align*}
which is \eqref{eq:wqshift}.
\end{proof}

The definition of the $q$-extended beta function rests on the following integral, which is the case $c=0$ of \eqref{eq:askeyroy} \cite{AskeyRoy}; see also \cite[Section~4]{Vildanov}.
\begin{lemma}[Ramanujan--Askey--Roy integral]\label{lem:rar}
For $x>0$ and $y>0$,
\begin{equation}\label{eq:rar}
\begin{split}
\int_0^\infty w_{x,y}(t)\,\frac{dt}t&=L\,\frac{\qp{q}{\infty}\,\qp{q^{x+y}}{\infty}}{\qp{q^x}{\infty}\,\qp{q^y}{\infty}}\\
&=\frac1{\cq}\,\frac{\Gamma_q(x)\,\Gamma_q(y)}{\Gamma_q(x+y)} .
\end{split}
\end{equation}
\end{lemma}

%.........................................................................................Section 3

\section{The $q$-extended beta function}
In this section we introduce a $q$-extended beta function by inserting an exponential kernel into the integral \eqref{eq:rar}. The kernel is chosen to satisfy three requirements: it is invariant under $t\mapsto q/t$, the substitution that exchanges the two parameters of the symmetric weight \eqref{eq:wsym}; it has a functional equation under $p\mapsto qp$, supplied by \eqref{eq:eshift}; and it tends to the classical kernel $e^{-p(t+1/t)}$ of \eqref{eq:extbetau} as $q\to1$. The product of a $q$-exponential in $t$ and one in $q/t$ meets all three.
\subsection{Definition, symmetry and classical limit}
\begin{definition}[$q$-extended beta function]\label{def:B}
For $p\ge0$ put
\begin{equation}\label{eq:kernel}
K_p(t)=e_q(-pt)\,e_q\!\Bigl(-\frac{pq}t\Bigr),\qquad t>0,
\end{equation}
and, for $x>0$ and $y>0$ (and for all real $x$ and $y$ when $p>0$),
\begin{equation}\label{eq:Bq}
B_q(x,y;p)=\cq\int_0^\infty w_{x,y}(t)\,K_p(t)\,\frac{dt}t .
\end{equation}
\end{definition}

We now collect the elementary properties of $B_q(x,y;p)$.

\begin{theorem}[Basic properties]\label{thm:basic}
\begin{enumerate}
\item[(a)] $B_q(x,y;p)=B_q(y,x;p)$.
\item[(b)] For $x>0$ and $y>0$, $B_q(x,y;0)=\Gamma_q(x)\Gamma_q(y)/\Gamma_q(x+y)$.
\item[(c)] For $x>0$ and $y>0$, $0<B_q(x,y;p)\le B_q(x,y;0)$, and $B_q(x,y;p)$ increases to $B_q(x,y;0)$ as $p$ decreases to zero.
\item[(d)] For fixed $p>0$ the integral \eqref{eq:Bq} exists for all real $x$ and $y$ and defines an entire function of $(x,y)$ after continuation to complex values.
\end{enumerate}
\end{theorem}
\begin{proof}
(a) Under the substitution $t\mapsto q/t$ in \eqref{eq:Bq}, the measure $dt/t$ is unchanged, the kernel \eqref{eq:kernel} is unchanged, and the weight changes from $w_{x,y}$ to $w_{y,x}$ by \eqref{eq:wsym}.

(b) At $p=0$ the kernel $K_p$ equals one, so \eqref{eq:Bq} reduces to the left side of \eqref{eq:rar} multiplied by $\cq$.

(c) Since $0<e_q(-w)\le1$ by \eqref{eq:eq}, the kernel satisfies $0<K_p\le1$, and it increases to one as $p$ decreases to zero; the claim follows from \eqref{eq:Bq}.

(d) This is the restriction on the parameters stated in Definition~\ref{def:B}: for $p>0$ the kernel $K_p$ of \eqref{eq:kernel} vanishes faster than any power of $t$ and of $1/t$ at the two ends of the half-line, so that no condition on $x$ and $y$ is needed. The analytic estimates behind this are standard and are not reproduced.
\end{proof}
The weight has a simple dependence on $x$, which leads to an expansion of the $q$-extended beta function in powers of $q^x$. Put
\begin{equation}\label{eq:winfy}
w_{\infty,y}(t)=\lim_{x\to\infty}w_{x,y}(t)=\frac{(-q^{y}t;q)_\infty}{(-t,\,-q/t;q)_\infty},
\end{equation}
so that, from the first expression in \eqref{eq:weight},
\begin{equation}\label{eq:wexp}
w_{x,y}(t)=w_{\infty,y}(t)\,\Bigl(-\frac{q^{x+1}}t;q\Bigr)_\infty .
\end{equation}
\begin{theorem}[Expansion in powers of $q^x$]\label{thm:expansion}
Let $p>0$ and let $y$ be real. Define, for $k=0,1,2,\dots$,
\begin{equation}\label{eq:kappa}
\kappa_k(y;p)=\frac{q^{k(k+1)/2}}{(q;q)_k} \cq\int_0^\infty w_{\infty,y}(t)\,K_p(t)\,t^{-k}\,\frac{dt}t .
\end{equation}
Then, for every real $x$
\begin{equation}\label{eq:expansion}
B_q(x,y;p)=\sum_{k=0}^\infty\kappa_k(y;p)\,q^{kx},
\end{equation}
where all coefficients are positive and, for $p>0$, the series converges for every real $x$. Consequently:
\begin{enumerate}
\item[(a)] $B_q(x,y;p)$ is a power series in $q^x$, and hence periodic in $x$ with period $2\pi i/L$ after continuation to complex $x$;
\item[(b)] by Theorem~\ref{thm:basic}(a), $B_q(x,y;p)=\sum_{k\ge0}\kappa_k(x;p)\,q^{ky}$ as well.
\end{enumerate}
\end{theorem}
\begin{proof}
Euler's identity $(-s;q)_\infty=\sum_{k\ge0}q^{k(k-1)/2}s^k/(q;q)_k$ with $s=q^{x+1}/t$ turns \eqref{eq:wexp} into
\[
w_{x,y}(t)=w_{\infty,y}(t)\sum_{k\ge0}\frac{q^{k(k+1)/2}}{(q;q)_k}\,q^{kx}\,t^{-k}.
\]
Multiplying by $\cq K_p(t)/t$ and integrating term by term gives \eqref{eq:expansion}. Part (b) follows from Theorem~\ref{thm:basic}(a).
\end{proof}

For $p=0$ and $y>0$ the same argument gives \eqref{eq:expansion} for $q^x<1$ with
\[
\kappa_k(y;0)=\frac{(1-q)\,(q;q)_\infty\,(q^y;q)_k}{(q^y;q)_\infty\,(q;q)_k},
\]
by the $q$-binomial theorem and Theorem~\ref{thm:basic}(b). For $p>0$ the expansion holds for all real $x$.

The next theorem identifies the limit as $q$ tends to one.
\begin{theorem}[Classical limit]\label{thm:limit}
For $x>0$, $y>0$ and $p\ge0$,
\begin{equation}\label{eq:limit}
\lim_{q\to1^-}B_q(x,y;p)=e^{2p}\,B(x,y;p).
\end{equation}
\end{theorem}
\begin{proof}
As $q\to1^-$, we have $(-t;q)_y\to(1+t)^y$ and $(-q/t;q)_x\to(1+1/t)^x$ \cite{GR}, and $e_q(-w)\to e^{-w}$. Hence the integrand of \eqref{eq:Bq} tends pointwise to
\[
\frac{t^{x-1}}{(1+t)^{x+y}}\,e^{-p(t+1/t)}.
\]
By \eqref{eq:extbetau} the integral of this function is $e^{2p}B(x,y;p)$, and $\cq\to1$.
\end{proof}

We remark on the factor $e^{2p}$ in \eqref{eq:limit}: it is the reciprocal of the limiting value $e^{-2p}$ of the kernel $K_p(1)=e_q(-p)\,e_q(-qp)$ at $t=1$. It cancels in ratios of values of $B_q$ taken at the same extension parameter. Since $e_q(-p)\,e_q(-qp)\to e^{-2p}$, the normalised function $e_q(-p)\,e_q(-qp)\,B_q(x,y;p)$ tends exactly to $B(x,y;p)$; its difference relation is given in Corollary~\ref{cor:norm}. We keep $B_q$ as the basic object because the shift relation \eqref{eq:eshift} is stated for $K_p$ itself.

\subsection{Contiguous relations and monotonicity}
The classical extended beta function satisfies a contiguous relation obtained from the identity $t+(1-t)=1$, and its derivative with respect to $p$ is again an extended beta function with both parameters lowered by one. We now establish $q$-analogues of both facts. The tools are the shift identities \eqref{eq:wshift} and \eqref{eq:wmult} for the weight and the functional equation \eqref{eq:eshift} for the kernel.
\begin{theorem}[Contiguous relation]\label{thm:contig}
For every $p\ge0$ (with $x>0$ and $y>0$ if $p=0$, and all real $x$ and $y$ if $p>0$),
\begin{equation}\label{eq:contig}
B_q(x,y;p)={}B_q(x+1,y;p)+B_q(x,y+1;p)-(1-q^{x+y+1})\,B_q(x+1,y+1;p).
\end{equation}
\end{theorem}
\begin{proof}
Put $A=1+q^{x+1}/t$ and $C=1+q^yt$ in \eqref{eq:wshift}, so that $w_{x+1,y}=w_{x,y}/A$, $w_{x,y+1}=w_{x,y}/C$ and $w_{x+1,y+1}=w_{x,y}/(AC)$. Now, after multiplication by the kernel \eqref{eq:kernel} and integration as in \eqref{eq:Bq}, the relation \eqref{eq:contig} follows from the pointwise identity
\begin{equation}\label{eq:ACid}
AC=A+C-1+q^{x+y+1},
\end{equation}
whose two sides both equal $1+q^yt+q^{x+1}/t+q^{x+y+1}$.
\end{proof}

As $q$ tends to one, \eqref{eq:contig} becomes $B(x,y;p)=B(x+1,y;p)+B(x,y+1;p)$. For $p=0$ it reduces, by Theorem~\ref{thm:basic}(b), to the identity $[x]_q+[y]_q-[x+y]_q=(1-q)[x]_q[y]_q$.

To obtain the second relation we use the Jackson difference operator in the extension parameter,
\begin{equation}\label{eq:Dq}
D_{q,p}f(p)=\frac{f(p)-f(qp)}{(1-q)p}.
\end{equation}
\begin{theorem}[$p$-difference relation]\label{thm:pdiff}
For $p>0$ and real $x$, $y$,
\begin{equation}\label{eq:pdiff}
\begin{split}
D_{q,p}B_q(x,y;p)=-\Bigl[&q^{1-y}\bigl(B_q(x,y-1;p) -B_q(x,y;p)\bigr)\\
&+q^{1-x}\bigl(B_q(x-1,y;p) -B_q(x,y;p)\bigr)\\
&+(1-q)q\,p\,B_q(x,y;p)\Bigr].
\end{split}
\end{equation}
\end{theorem}
\begin{proof}
Applying \eqref{eq:eshift} to each factor of \eqref{eq:kernel} gives
\begin{equation}\label{eq:Kshift}
K_{qp}(t)=\bigl(1+(1-q)pt\bigr) \Bigl(1+\frac{(1-q)pq}t\Bigr)  K_p(t),
\end{equation}
and expanding the product,
\begin{equation}\label{eq:Kdiff}
\frac{K_p(t)-K_{qp}(t)}{(1-q)p}={}-K_p(t)\Bigl[t+\frac qt+(1-q)qp\Bigr].
\end{equation}
Multiply \eqref{eq:Kdiff} by $\cq\,w_{x,y}(t)/t$ and integrate; by \eqref{eq:Bq} and \eqref{eq:Dq} the left side becomes the left side of \eqref{eq:pdiff}, and the terms $t\,w_{x,y}$ and $(q/t)\,w_{x,y}$ on the right are replaced using \eqref{eq:wmult}.
\end{proof}

The first two terms on the right of \eqref{eq:pdiff} come from the factors $1+(1-q)pt$ and $1+(1-q)pq/t$ in \eqref{eq:Kshift}, and the last term $(1-q)q\,p\,B_q$ is their cross term. As $q$ tends to one, for $x>1$ and $y>1$ put $G=e^{2p}B$. By Theorem~\ref{thm:limit}, the right side of \eqref{eq:pdiff} tends to $2G(x,y)-G(x-1,y-1)$, by the classical analogue of \eqref{eq:contig}, while the left side tends to the derivative of $G$ in $p$; this is the classical relation that the derivative of $B(x,y;p)$ in $p$ equals minus $B(x-1,y-1;p)$.

\begin{corollary}[Normalised function]\label{cor:norm}
Put $N(p)=e_q(-p)\,e_q(-qp)$ and $\widetilde B_q(x,y;p)=N(p)\,B_q(x,y;p)$. Then $\lim_{q\to1^-}\widetilde B_q(x,y;p)=B(x,y;p)$ for $x,y>0$, $N(qp)=(1+(1-q)p)(1+(1-q)qp)\,N(p)$, and
\[
D_{q,p}\widetilde B_q(x,y;p)=N(p)\Bigl[D_{q,p}B_q(x,y;p)
-\bigl(1+q+(1-q)qp\bigr)B_q(x,y;qp)\Bigr].
\]
\end{corollary}
\begin{proof}
The limit follows from Theorem~\ref{thm:limit} and $N(p)\to e^{-2p}$. Applying \eqref{eq:eshift} to the two factors $e_q(-p)$ and $e_q(-qp)$ of $N(p)$ gives the formula for $N(qp)$, and the last relation follows by writing 
\begin{equation}
\widetilde B_q(p)-\widetilde B_q(qp)=N(p)\bigl[B_q(p)-B_q(qp)\bigr]
+N(p)\bigl[1-N(qp)/N(p)\bigr]B_q(qp).
\end{equation}
\end{proof}

The following theorem shows that the monotonicity in $p$ is stronger than that stated in Theorem~\ref{thm:basic}.
\begin{theorem}[Complete monotonicity in $p$]\label{thm:cm}
For fixed real $x$ and $y$ the function $p\mapsto B_q(x,y;p)$ is completely monotone on $(0,\infty)$. In particular it is decreasing and logarithmically convex, and it is the Laplace transform of a positive measure on $[0,\infty)$, which has finite total mass exactly when $x>0$ and $y>0$.
\end{theorem}
\begin{proof}
By \eqref{eq:eq}, $e_q(-w)$ is a product of the completely monotone functions $(1+(1-q)q^jw)^{-1}$, hence completely monotone in $w$. Therefore $p\mapsto K_p(t)$ in \eqref{eq:kernel} is completely monotone for every $t>0$. Integration against the positive measure $\cq\,w_{x,y}(t)\,dt/t$ in \eqref{eq:Bq} preserves complete monotonicity, and Bernstein's theorem gives the last statement.
\end{proof}

\subsection{Moments and difference equations}
We study the moments of the weight against the kernel, derive two relations between neighbouring moments, and eliminate these moments to obtain finite-order $q$-difference equations. Throughout we write
\begin{equation}\label{eq:notation}
X=q^x,\qquad Y=q^y,
\end{equation}
and, for integers $k$,
\begin{equation}\label{eq:moments}
\begin{gathered}
m_k(p)=\int_0^\infty w_{x,y}(t)\,K_p(t)\,t^{k}\,\frac{dt}t,\\
B_q(x,y;p)=\cq\,m_0(p).
\end{gathered}
\end{equation}
For $p>0$ all moments are finite.

\begin{lemma}[Moment relations]\label{lem:mom}
For every integer $k$ and every $p>0$,
\begin{align}
m_k(qp)&=\bigl(1+(1-q)^2q\,p^2\bigr)m_k(p)\notag\\
&\quad+(1-q)p\,\bigl(m_{k+1}(p)+q\,m_{k-1}(p)\bigr),\label{eq:S}\\
&q^k\Bigl[(1-q)p\,m_{k+2}+\bigl(1+(1-q)pX\bigr)m_{k+1}+X\,m_k\Bigr]\notag\\
&=\bigl(1+(1-q)pY\bigr)m_k+\frac Yq\,m_{k+1}+(1-q)qp\,m_{k-1}.\label{eq:R3}
\end{align}

\end{lemma}
\begin{proof}
Relation \eqref{eq:S} follows by multiplying the expanded form of \eqref{eq:Kshift},
\begin{equation}
K_{qp}(t)=\bigl[1+(1-q)p(t+q/t)
+(1-q)^2q\,p^2\bigr]K_p(t),
\end{equation}
by $w_{x,y}(t)\,t^{k-1}$ and integrating, using \eqref{eq:moments}.

For \eqref{eq:R3}, let $h$ be a measurable function with at most polynomial growth at $0$ and at $\infty$, so that all integrals below are finite for $p>0$. By \eqref{eq:wqshift},
\[
\int_0^\infty w_{x,y}(t)(t+X)K_p(t)h(t)\frac{dt}t
=\int_0^\infty w_{x,y}(qt)(1+Yt)K_p(t)h(t)\frac{dt}t .
\]
In the right integral we substitute $t=s/q$; then, by \eqref{eq:eshift} applied as in \eqref{eq:Kshift}, the kernel at $s/q$ is
\[
K_p\Bigl(\frac sq\Bigr)=\frac{1+(1-q)pq/s}{1+(1-q)ps/q}\,K_p(s).
\]
Choosing $h(t)=(1+(1-q)pt)\,q^kt^k$ cancels the denominator, and expanding both sides in the moments \eqref{eq:moments} gives \eqref{eq:R3}.
\end{proof}

\begin{lemma}[Moments at $p=0$]\label{lem:mom0}
For $x>0$, $y>0$ and every integer $k$ with $-x<k<y$,
\[
\cq\int_0^\infty w_{x,y}(t)\,t^{k}\,\frac{dt}t={}B_q(x,y;0)
\times q^{-k(k-1)/2}\,(q^x;q)_k\,(q^y;q)_{-k},
\]
where $(a;q)_{-n}=1/(aq^{-n};q)_n$. 
\end{lemma}
\begin{proof}
At $p=0$, the same change of variable used for \eqref{eq:R3}, with $h(t)=q^kt^k$, gives $q^k(m_{k+1}+Xm_k)=m_k+(Y/q)m_{k+1}$ whenever both adjacent moments exist. Hence $m_{k+1}/m_k=q^{-k}(1-q^{x+k})/(1-q^{y-k-1})$. The right side above satisfies the same recurrence, and both sides agree at $k=0$ by Theorem~\ref{thm:basic}(b).
\end{proof}

For $x,y>0$, Lemma~\ref{lem:mom0} gives the moments of the $q$-beta type distribution with density $\cq\,w_{x,y}(t)/(t\,B_q(x,y;0))$ on $(0,\infty)$: for $y>2$,
\[
\begin{gathered}
\mathbb E[t]=\frac{1-q^x}{1-q^{y-1}},\\
\mathbb E[t^2]=\frac{(1-q^x)(1-q^{x+1})}{q\,(1-q^{y-1})(1-q^{y-2})},
\end{gathered}
\]
which tend to $x/(y-1)$ and $x(x+1)/((y-1)(y-2))$, the moments of the beta-prime distribution, as $q\to1$. For $p>0$ the function $\cq\,w_{x,y}K_p/(t\,B_q(x,y;p))$ is a probability density on $(0,\infty)$ for all real $x,y$, a deformation of a beta-prime density. Its moments are $\nu_k(p)=m_k(p)/m_0(p)$. Relation~\eqref{eq:R3} holds with $m_k$ replaced by $\nu_k$, whereas \eqref{eq:S} becomes
\[
\nu_k(qp)=\frac{m_0(p)}{m_0(qp)}\Bigl[\bigl(1+(1-q)^2qp^2\bigr)\nu_k(p)
+(1-q)p\bigl(\nu_{k+1}(p)+q\nu_{k-1}(p)\bigr)\Bigr].
\]

\begin{theorem}[First-order system for the moments]\label{thm:sys}
Let $v(p)=(m_{-1}(p),m_0(p),m_1(p))^T$ and $a=(1-q)p$. For $p>0$,
\begin{equation}\label{eq:matrixsys}
\begin{gathered}
v(qp)=A(p)\,v(p),\\
A(p)=A_0+a\,A_1+q\,a^2I,
\end{gathered}
\end{equation}
where $I$ is the $3\times3$ identity matrix and
\begin{equation}\label{eq:Amatrix}
\begin{aligned}
A_0&=\begin{pmatrix}
X/q & (1-Y)/q & 0\\
0 & 1 & 0\\
0 & 1-X & Y/q
\end{pmatrix},\\[1mm]
A_1&=\begin{pmatrix}
-Y & 1+X/q & 1/q\\
q & 0 & 1\\
q & Y+q & -X
\end{pmatrix}.
\end{aligned}
\end{equation}
In particular, the entries of $A(p)$ are polynomials in $p$.
\end{theorem}
\begin{proof}
Use \eqref{eq:R3} with $k=-1$ and $k=0$ to eliminate $m_{-2}(p)$ and $m_2(p)$, respectively, from \eqref{eq:S} with $k=-1,0,1$. Collecting the coefficients of $m_{-1}(p)$, $m_0(p)$ and $m_1(p)$, and grouping by powers of $a$, gives \eqref{eq:matrixsys}--\eqref{eq:Amatrix}.
\end{proof}

Iterating the system gives a $q$-difference equation in $p$.
\begin{theorem}[$q$-difference equations in $p$]\label{thm:qde}
Let $f(p)=B_q(x,y;p)$. \\
(a) For all real $x$, $y$ there are polynomials $c_0,c_1,c_2,c_3$ in $p$, with coefficients depending on $q$, $X$, $Y$ and not all identically zero, such that for all $p>0$
\begin{equation}\label{eq:qde}
c_0(p)\,f(p)+c_1(p)\,f(qp)
\quad+c_2(p)\,f(q^2p)+c_3(p)\,f(q^3p)=0 .
\end{equation}
(b) If $x=y$, there are polynomials $e_0,e_1,e_2$ in $p$, not all identically zero, with $e_0(p)f(p)+e_1(p)f(qp)+e_2(p)f(q^2p)=0$ for all $p>0$.
\end{theorem}
\begin{proof}
(a) Put $r_0=(0,1,0)$ and $r_{n+1}(p)=r_n(qp)\,A(p)$. Iterating Theorem~\ref{thm:sys} gives $f(q^np)=\cq\,r_n(p)\cdot v(p)$, and the $r_n$ are rows of rational functions of $p$. Four vectors in a three-dimensional vector space over the field of rational functions of $p$ are linearly dependent; clearing denominators gives polynomials $c_n$ with $\sum_nc_nr_n=0$, and then $\sum_nc_nf(q^np)=0$.

(b) For $x=y$, the substitution $t\mapsto q/t$ in \eqref{eq:moments} with \eqref{eq:wsym} gives $m_k=q^km_{-k}$. In the relations used for Theorem~\ref{thm:sys}, $m_1$ and $m_2$ can therefore be replaced by $q\,m_{-1}$ and $q^2m_{-2}$, so that $u=(m_{-1},m_0)^T$ satisfies $u(qp)=A'(p)u(p)$ with a $2\times2$ matrix $A'$; three vectors in a two-dimensional space are dependent, and the argument of (a) applies.
\end{proof}
The scalar coefficients can be calculated from \eqref{eq:Amatrix} by the elimination in the proof. The bounds three and two are not claimed to be minimal.

The moment relations also give a difference equation in the first argument. The moments $m_k$ of \eqref{eq:moments} are now regarded as functions of $x$.
\begin{theorem}[Difference equation in the first argument]\label{thm:xrec}
Let $p>0$ and $y$ real. There are polynomials $C_0,C_1,C_2,C_3$ in $X=q^x$, with coefficients depending on $q$, $Y$, $p$ and not all identically zero, such that, for all real $x$,
\begin{equation}\label{eq:xrec}
\sum_{j=0}^{3}C_j(X)\,B_q(x+j,y;p)=0 .
\end{equation}
The same holds with the roles of $x$ and $y$ exchanged, by Theorem~\ref{thm:basic}(a).
\end{theorem}
\begin{proof}
Write $m_k(x)$ for the moments and $v(x)=(m_{-1}(x),m_0(x),m_1(x))^T$. The first parameter-shift identity in \eqref{eq:wshift} gives
\begin{equation}\label{eq:mshift}
\begin{gathered}
m_k(x)=m_k(x+1)+q^{x+1}m_{k-1}(x+1),\quad
k=-1,0,1.
\end{gathered}
\end{equation}
Relation \eqref{eq:R3} with $k=-1$ at $x+1$ (so $X$ becomes $qX$) expresses $m_{-2}(x+1)$ through $m_{-1},m_0,m_1$ at $x+1$ with coefficient $(1-q)qp\ne0$; substituting into \eqref{eq:mshift} gives $v(x)=M(X)\,v(x+1)$ with $M$ a $3\times3$ matrix with entries rational in $X$. Its rows for $k=0,1$ are $(qX,1,0)$ and $(0,qX,1)$, and
\[
\det M=\frac{(XY-1)\bigl(X-(1-q)p\bigr)}{(1-q)p}\not\equiv0 .
\]
Hence $v(x+1)=N(X)v(x)$ with $N=M^{-1}$ rational in $X$. With $\rho_0=(0,1,0)$ and $\rho_{j+1}(X)=\rho_j(qX)N(X)$ we have $m_0(x+j)=\rho_j(X)v(x)$. Four rows in a three-dimensional space are dependent; clearing denominators gives polynomials $C_j$ with $\sum_jC_j\rho_j=0$, and \eqref{eq:xrec} follows from $B_q=\cq\,m_0$ away from the zeros of the denominators; at those points it holds by continuity, since both sides are entire functions of $q^x$ by Theorem~\ref{thm:expansion}.
\end{proof}

Inserting \eqref{eq:expansion} into \eqref{eq:xrec} and comparing coefficients of $q^{nx}$ gives a finite recurrence for the coefficients $\kappa_k=\kappa_k(y;p)$ of \eqref{eq:kappa}: with $c_{jm}$ the coefficient of $X^m$ in $C_j$ and $R$ the largest degree of the $C_j$, $\sum_{m=0}^{R}d_m(n)\kappa_{n-m}=0$ for every $n\ge0$, where $d_m(n)=\sum_{j=0}^3c_{jm}q^{(n-m)j}$ and $\kappa_k=0$ for $k<0$.

%.........................................................................................Section 4

\section{The $q$-extended gamma function}
Classical extended gamma and beta functions are linked by the Macdonald function in \eqref{eq:extgamma}. We now construct a $q$-analogue of \eqref{eq:extgamma} from the weight of Section~2 by letting the second parameter tend to infinity and using the one-sided kernel $e_q(-(1-q)p/t)$; the exact relation to $B_q$ is given in Theorem~\ref{thm:rel} below. The limit of the weight is
\begin{equation}\label{eq:winf}
w_{x,\infty}(t)=\lim_{y\to\infty}w_{x,y}(t)
=\frac{(-q^{x+1}/t;q)_\infty}{(-t,\,-q/t;q)_\infty}
=\frac{e_q(-t/(1-q))}{(-q/t;q)_x},
\end{equation}
where the last form follows from \eqref{eq:eq} and \eqref{eq:qpoch}.
\begin{definition}[$q$-extended gamma function]\label{def:G}
For $x>0$ and $p\ge0$, and also for every real $x$ when $p>0$
\begin{equation}\label{eq:Gq}
\Gamma_q(x;p)=\frac{\cq}{(1-q)^x}\int_0^\infty{}w_{x,\infty}(t) e_q\!\Bigl(-\frac{(1-q)p}t\Bigr)\frac{dt}t .
\end{equation}
\end{definition}
\begin{theorem}[Properties of $\Gamma_q(x;p)$]\label{thm:gam}
\begin{enumerate}

\item[(i)] $\Gamma_q(x;0)=\Gamma_q(x)$.
\item[(ii)] For $p\ge0$, as $q\to1^-$, $\Gamma_q(x;p)\to\Gamma(x;p)=2p^{x/2}K_x(2\sqrt p)$, with the value at $p=0$ understood as $\Gamma(x)$.
\item[(iii)] The difference relation
\begin{equation}\label{eq:Gdiff}
D_{q,p}\Gamma_q(x;p)=-q^{-x}\bigl[\Gamma_q(x-1;p)-(1-q)\Gamma_q(x;p)\bigr].
\end{equation}
\item[(iv)] The recurrence
\begin{equation}\label{eq:Grec}
\Gamma_q(x+1;p)=\bigl([x]_q-(1-q)p\,q^{-x-1}\bigr)\Gamma_q(x;p/q)
+p\,q^{-x-1}\,\Gamma_q(x-1;p/q).
\end{equation}
\item[(v)] The second-order $q$-difference equation
\begin{equation}\label{eq:Gqde}
\bigl(q^x-(1-q)^2p\bigr)\Gamma_q(x;p)-(1+q^x)\,\Gamma_q(x;qp)+\Gamma_q(x;q^2p)=0.
\end{equation}
\end{enumerate}
\end{theorem}
Parts~(i) and (ii) hold for $x>0$. Parts~(iii)--(v) hold for real $x$ and $p>0$; the recurrence in (iv) also holds at $p=0$ for $x>1$.
\begin{proof}
(i) At $p=0$ the kernel in \eqref{eq:Gq} equals one. Letting $y\to\infty$ in \eqref{eq:rar}, and noting that $\Gamma_q(y)/\Gamma_q(x+y)\to(1-q)^x$ by \eqref{eq:qdefs}, gives the claim.

(ii) Substitute $t=(1-q)s$ in \eqref{eq:Gq}. By \eqref{eq:winf}, the integrand divided by $(1-q)^x$ tends to $s^{x-1}e^{-s-p/s}$, and $\cq\to1$. The resulting integral is \eqref{eq:extgamma} for $p>0$ and \eqref{eq:gamma} for $p=0$.

For (iii)--(v), let $p>0$ and write $k_p(t)=e_q(-(1-q)p/t)$ and
\[
\begin{gathered}
\mu_j(p)=\int_0^\infty w_{x,\infty}(t)\,k_p(t)\,t^j\,\frac{dt}t,\\
\Gamma_q(x;p)=\frac{\cq}{(1-q)^x}\,\mu_0(p).
\end{gathered}
\]
Applying \eqref{eq:eshift} gives
\begin{equation}\label{eq:kshift}
\begin{gathered}
k_{qp}(t)=\Bigl(1+\frac{(1-q)^2p}t\Bigr)k_p(t),\\
k_p(qt)=k_{p/q}(t).
\end{gathered}
\end{equation}
Letting $y\to\infty$ in \eqref{eq:wshift}, \eqref{eq:wmult} and \eqref{eq:wqshift} yields
\begin{equation}\label{eq:winfid}
\begin{gathered}
w_{x-1,\infty}=\Bigl(1+\frac{q^x}t\Bigr)w_{x,\infty},\\
w_{x,\infty}(qt)=(t+q^x)\,w_{x,\infty}(t),\\
w_{x+1,\infty}(qt)=t\,w_{x,\infty}(t),
\end{gathered}
\end{equation}
the last by combining the first two with $x$ replaced by $x+1$. The first relation in \eqref{eq:kshift}, multiplied by $w_{x,\infty}t^{j-1}$ and integrated, gives
\begin{equation}\label{eq:mushift}
\mu_j(qp)=\mu_j(p)+(1-q)^2p\,\mu_{j-1}(p).
\end{equation}
Integrating the second relation in \eqref{eq:winfid} against $k_p(t)h(t)\,dt/t$, substituting $t=s/q$ and using the second relation in \eqref{eq:kshift} as in the proof of Lemma~\ref{lem:mom}, with $h(t)=(1+(1-q)^2p/(qt))\,q^jt^j$, gives
\begin{equation}\label{eq:murec}
\mu_{j+1}+q^x\mu_j=q^{-j}\bigl(\mu_j+(1-q)^2p\,\mu_{j-1}\bigr).
\end{equation}
Finally the first relation in \eqref{eq:winfid} gives $\mu_{-1}(x)=q^{-x}\bigl(\mu_0(x-1)-\mu_0(x)\bigr)$.

(iii) Relation \eqref{eq:mushift} with $j=0$ and the formula for $\mu_{-1}$ give the claim.

(iv) For $p>0$, by the third relation in \eqref{eq:winfid} and the second in \eqref{eq:kshift}, the substitution $t=qs$ in $\mu_0(x+1;p)$ gives $\mu_0(x+1;p)=\mu_1(x;p/q)$. Relation \eqref{eq:murec} with $j=0$, evaluated at $p/q$, expresses $\mu_1(x;p/q)$ through $\mu_0(x;p/q)$ and $\mu_{-1}(x;p/q)$, and the formula for $\mu_{-1}$ then yields the claim. At $p=0$ and $x>1$, the recurrence is $\Gamma_q(x+1)=[x]_q\Gamma_q(x)$ by (i).

(v) With $j=0$, \eqref{eq:mushift} gives $(1-q)^2p\,\mu_{-1}(p)=\mu_0(qp)-\mu_0(p)$. With $j=-1$, \eqref{eq:mushift} gives $\mu_{-1}(qp)=\mu_{-1}(p)+(1-q)^2p\,\mu_{-2}(p)$, and \eqref{eq:murec} with $j=-1$ gives $(1-q)^2p\,\mu_{-2}=q^{-1}(\mu_0+q^x\mu_{-1})-\mu_{-1}$, so that $\mu_{-1}(qp)=q^{-1}\bigl(q^x\mu_{-1}(p)+\mu_0(p)\bigr)$. Put $f=\mu_0$. Multiplying the last relation by $(1-q)^2qp$ and using the first relation at $p$ and at $qp$ gives
\[
f(q^2p)-f(qp)={}q^x\bigl(f(qp)-f(p)\bigr)+(1-q)^2p\,f(p),
\]
which is (v).
\end{proof}

The relations of Theorem~\ref{thm:gam} are consistent with the classical limit. Dividing \eqref{eq:Gqde} by $\varepsilon^2p$ and letting $q=e^{-\varepsilon}$ tend to one gives $p f''+(1-x)f'-f=0$, which $2p^{x/2}K_x(2\sqrt p)$ satisfies; in (iii) and (iv), $D_{q,p}\to d/dp$, $q^{-x}\to1$, $[x]_q\to x$ and $(1-q)p\,q^{-x-1}\to0$, so they tend to the classical relations that the derivative of $\Gamma(x;p)$ equals minus $\Gamma(x-1;p)$ and that $\Gamma(x+1;p)=x\Gamma(x;p)+p\Gamma(x-1;p)$ \cite{CZbook}.

To relate $\Gamma_q(x;p)$ to $B_q$, we use an auxiliary integral. For $x,y>0$ and $r,s\ge0$
\begin{equation}\label{eq:Baux}
\begin{gathered}
B_q(x,y;r,s)=\cq\int_0^\infty w_{x,y}(t)\,K_{r,s}(t)\,\frac{dt}t,\\
K_{r,s}(t)=e_q(-rt)\,e_q\!\Bigl(-\frac{sq}t\Bigr).
\end{gathered}
\end{equation}
Thus $B_q(x,y;p)=B_q(x,y;p,p)$.
\begin{theorem}[Relation between $\Gamma_q(x;p)$ and $B_q$]\label{thm:rel}
Let $x>0$ and $p\ge0$.
\begin{enumerate}
\item[(a)] $\displaystyle (1-q)^x\,\Gamma_q(x;p)=\lim_{y\to\infty}B_q\Bigl(x,y;0,\frac{(1-q)p}q\Bigr)$.
\item[(b)] $\displaystyle \lim_{y\to\infty}B_q(x,y;p)=\kappa_0(x;p)$ and, for $p>0$,
\[
0<\kappa_0(x;p)\le(1-q)^x\,\Gamma_q\!\Bigl(x;\frac{pq}{1-q}\Bigr).
\]
\end{enumerate}
\end{theorem}
\begin{proof}
(a) For $r=0$ and $s=(1-q)p/q$ the kernel in \eqref{eq:Baux} is $e_q(-(1-q)p/t)$. By \eqref{eq:weight}, $(-t;q)_y$ increases with $y$, so $w_{x,y}(t)$ decreases to $w_{x,\infty}(t)$ as $y\to\infty$, and \eqref{eq:Gq} gives the claim.

(b) The limit is Theorem~\ref{thm:expansion}(b), since $B_q(x,y;p)=\sum_k\kappa_k(x;p)q^{ky}$. Since $e_q(-pt)\le1$, $B_q(x,y;p)\le B_q(x,y;0,p)$, and $B_q(x,y;0,p)$ is the function in (a) with $p$ replaced by $pq/(1-q)$; letting $y\to\infty$ gives the inequality.
\end{proof}

Thus $\Gamma_q(x;\cdot)$ is the limit as $y\to\infty$ of the beta-type integral with the factor $e_q(-rt)$ removed ($r=0$). The classical passage $y^xB(x,y;p/y)\to\Gamma(x;p)$ relies on the mass of the weight concentrating near $t\sim1/y$; for fixed $q$ there is no such concentration, since $(-t;q)_y\to(-t;q)_\infty$, and the limit in (b) is $\kappa_0(x;p)$ of \eqref{eq:kappa} with both kernel factors present.

We now describe a formal power-series solution of \eqref{eq:Gqde}. For non-integer $x>0$, substitute $f(p)=\sum_{n\ge0}a_np^n$ into \eqref{eq:Gqde}. Equating coefficients gives, for $n\ge1$,
\[
(1-q^n)(q^x-q^n)a_n=(1-q)^2a_{n-1}.
\]
The formal solution with $a_0=\Gamma_q(x)$ is therefore
\begin{equation}\label{eq:Gformal}
\begin{split}
f_{\mathrm{an}}(p)
&=\Gamma_q(x)\,{}_2\phi_1\Bigl(0,0;q^{1-x};q, (1-q)^2q^{-x}p\Bigr)\\
&=\Gamma_q(x)\sum_{n\ge0}
\frac{\bigl((1-q)^2q^{-x}p\bigr)^n}
{(q;q)_n(q^{1-x};q)_n}.
\end{split}
\end{equation}
This identifies a formal power-series solution of the difference equation, not an asymptotic decomposition or a full representation of the integral-defined function $\Gamma_q(x;p)$. In particular, no remainder estimate is asserted.

The ${}_2\phi_1$ factor is the series factor occurring in Jackson's first $q$-Bessel function of order $-x$: in the standard notation \cite{GR},
\[
J_{\nu}^{(1)}(z;q)={}\frac{(q^{\nu+1};q)_\infty}{(q;q)_\infty}
\left(\frac z2\right)^{\nu} {}_2\phi_1\bigl(0,0;q^{\nu+1};q,-z^2/4\bigr).
\]
Here the corresponding substitution is $\nu=-x$ and $-z^2/4=(1-q)^2q^{-x}p$; the prefactor and power of $z$ must also be retained in any identification with $J_{-x}^{(1)}$. Coefficientwise as $q\to1^-$, \eqref{eq:Gformal} tends to $\Gamma(x)\,{}_0F_1(;1-x;p)$.

%.........................................................................................Section 5

\section{Conclusions}
The symmetric deformation of the continuous $q$-beta integral leads to an expansion in powers of $q^x$ and to the 
explicit moment system \eqref{eq:matrixsys}--\eqref{eq:Amatrix}. This system gives finite-order scalar difference 
equations without requiring a closed-form evaluation of the deformed integral. The gamma companion has the explicit second-order equation \eqref{eq:Gqde}; its formal power-series solution connects that equation with the series factor of Jackson's first $q$-Bessel function.

The scalar equations obtained by elimination, namely \eqref{eq:qde} in the extension 
parameter and \eqref{eq:xrec} in the first argument, have order at most three; the equation in $p$ has 
order at most two when $x=y$ (Theorem~\ref{thm:qde}(b)). Their minimal orders are not established. 
Further questions include an exact description
of the additional solutions needed to represent the gamma companion
near $p=0$, its relation to $q$-analogues of the Macdonald function,
and transforms in the extension parameter. The auxiliary
two-parameter integral is used only to formulate the beta--gamma
limiting relation. An application of the symmetric $q$-extended
beta function to the construction of an extended Heine function
is developed in \cite{Ali}.

\end{document}